\documentclass[12pt]{amsart}
\usepackage{fullpage,url,amssymb,enumerate,colonequals}
\usepackage{mathrsfs}
\usepackage[section]{placeins}
\usepackage{MnSymbol}
\usepackage{listings}
\usepackage{enumitem} % for the lists (added by Nicolas)

\usepackage{extarrows}
\usepackage{lscape}
\usepackage[all,cmtip]{xy}
\usepackage{graphicx} % Required for inserting images
\usepackage{todonotes}
\usepackage[indLines=true, noEnd=false]{algpseudocodex}
\usepackage[OT2,T1]{fontenc}
\usepackage{color}
\usepackage[
        colorlinks, citecolor=darkgreen,
        backref,
        pdfauthor={Nuno Freitas},
]{hyperref}
\usepackage{comment}
\usepackage{multirow}
\usepackage{mathtools}

\makeatletter
\newcommand*{\addFileDependency}[1]{% argument=file name and extension
  \typeout{(#1)}
  \@addtofilelist{#1}
  \IfFileExists{#1}{}{\typeout{No file #1.}}
}
\makeatother

\newcommand{\complex}{\mathbb{C}}
\newcommand{\F}{\mathbb{F}}
\newcommand{\Fbar}{{\overline{\F}}}

\newcommand{\Q}{\mathbb{Q}}

\newcommand{\Z}{\mathbb{Z}}
\newcommand{\Qbar}{{\overline{\Q}}}

\newcommand{\rhobar}{{\overline{\rho}}}

\newcommand{\eps}{\varepsilon}

\newcommand{\calL}{\mathcal{L}}

\newcommand{\calN}{\mathcal{N}}
\newcommand{\calO}{\mathcal{O}}
\newcommand{\calP}{\mathcal{P}}
\newcommand{\calQ}{\mathcal{Q}}

\newcommand{\calW}{\mathcal{W}}

\newcommand{\Fp}{\mathfrak{p}}
\newcommand{\Fq}{\mathfrak{q}}

\newcommand{\n}{\mathfrak{n}}
\newcommand{\fp}{\mathfrak p}
\newcommand{\fq}{\mathfrak q}

\DeclareMathOperator{\Frob}{Frob}
\DeclareMathOperator{\Gal}{Gal}

\DeclareMathOperator{\Ind}{Ind}

\DeclareMathOperator{\Jac}{Jac}

\DeclareMathOperator{\Norm}{Norm}

\DeclareMathOperator{\ord}{ord}

\DeclareMathOperator{\Tr}{Tr}
\DeclareMathOperator{\Trace}{Trace}

\newcommand{\GL}{\operatorname{GL}}

\newcommand{\SL}{\operatorname{SL}}

\numberwithin{equation}{section}

\newtheorem{theorem}[equation]{Theorem}
\newtheorem{lemma}[equation]{Lemma}
\newtheorem{corollary}[equation]{Corollary}
\newtheorem{proposition}[equation]{Proposition}

\theoremstyle{definition}

\theoremstyle{remark}
\newtheorem{remark}[equation]{Remark}

\definecolor{darkgreen}{rgb}{0,0.5,0}

\makeatletter
\let\@wraptoccontribs\wraptoccontribs
\makeatother

\begin{document}

\title[Legendre descent]{Legendre descent for generalized Fermat equations}

\author{Nicolas Billerey}
\address{Laboratoire de Math\'ematiques Blaise Pascal,
    Universit\'e Clermont Auvergne et CNRS,
    Campus universitaire des C\'ezeaux,
    3, place Vasarely,
    63178 Aubi\`ere Cedex, France}
\email{nicolas.billerey@uca.fr}

\author{Imin Chen}

\address{Department of Mathematics, Simon Fraser University\\
Burnaby, BC V5A 1S6, Canada } \email{ichen@sfu.ca}

\author{Luis Dieulefait}

\address{Departament de Matem\`atiques i Inform\`atica,
Universitat de Barcelona (UB),
Gran Via de les Corts Catalanes 585,
08007 Barcelona, Spain;
Centre de Recerca Matem\`atica (CRM), Edifici C, Campus Bellaterra, 08193 Bellaterra, Spain}
\email{ldieulefait@ub.edu}

\author{Nuno Freitas}
\address{
Instituto de Ciencias Matem\'aticas, CSIC,
Calle Nicol\'as Cabrera
13--15, 28049 Madrid, Spain}
\email{nuno.freitas@icmat.es}

\date{\today}
\thanks{Billerey was supported by the ANR-23-CE40-0006-01 Gaec and ANR-25-CE40-4664 PPAL projects. Chen was supported by NSERC Discovery Grant RGPIN-2023-03457.}

\begin{abstract}
Let $5\leq r<3000$ be a prime such that $2$ is inert in the maximal totally real subfield of the \(r\)th cyclotomic extension. We prove that, for primes~$p$ sufficiently large, there are no nontrivial
primitive solutions $(a,b,c)$ with $c$ odd and $r\mid c$ to the generalized Fermat
equation
\[
x^r+y^r=z^p.
\]
The proof combines the modular method using a hyperelliptic Frey curve due to Kraus, with a new mod~$p$ to mod~$r$ contradiction switching argument we call {\it Legendre descent}, and results on the nonexistence of certain Kummer extensions.
\end{abstract}
\raggedbottom
\maketitle

%%%%%%%%%%%%%%%%%%%%%%%%%%%%%%%%%%%%%%%%%%%%%%%%%%%%%%
\section{Introduction}
%%%%%%%%%%%%%%%%%%%%%%%%%%%%%%%%%%%%%%%%%%%%%%%%%%%%%%

Since Wiles' proof of Fermat's Last Theorem, attention has shifted towards
the study of the \emph{generalized Fermat equation} (GFE for short)
\begin{equation}\label{E:GFE}
 Ax^r+By^q=Cz^p,
 \qquad p,q,r\in\Z_{\geq2},
 \qquad \frac1p+\frac1q+\frac1r<1,
\end{equation}
where $A,B,C\in\Z_{\neq0}$ are coprime. A solution $(a,b,c)\in\Z^3$ is
called \emph{non-trivial} if $abc\neq0$ and \emph{primitive} if
$\gcd(a,b,c)=1$. The triple $(r,q,p)$ is usually referred to as the
\emph{signature}.

A fundamental obstruction to applying the classical modular method to
\eqref{E:GFE} is that Frey elliptic curves are known only for a limited
collection of signatures. Darmon proposed in~\cite{DarmonDuke} replacing
Frey elliptic curves by higher dimensional \emph{Frey varieties}. These are
families of abelian varieties which become of $\GL_2$-type over suitable
totally real fields and therefore give rise to two-dimensional residual
Galois representations of bounded conductor. The resulting representations
can, in principle, be studied using Hilbert modularity.

In~\cite{xhyper_vol1_published,xhyper_vol2}, a modification of Darmon's program based on a hyperelliptic Frey curve due
to Kraus was used to initiate an approach to the equations
\begin{equation}\label{main-equ:other}
 x^r+y^r=z^p,
\end{equation}
of signature $(r,r,p)$, with $r\geq5$ a fixed prime and $p$ a prime allowed to vary. In this paper, we use this framework to prove new results on this equation.

Let $K=\Q(\zeta_r)^+$ be the maximal totally real subfield of~\(\Q(\zeta_r)\) where~\(\zeta_r\) denotes a primitive \(r\)th root of unity and consider the set
\begin{equation}\label{eq:prime-list-definition}
 \calL=\left\{r:5\leq r<3000,\quad r\text{ prime},\quad
        2 \text{ inert in } K \right\}
\end{equation}
containing $250$ prime numbers. Our main Diophantine result is the following.

\begin{theorem}\label{main-asymptotic-complete}
Let $r\in\calL$. There exists a constant $B(r)$ such that, for every prime
$p>B(r)$, equation~\eqref{main-equ:other} has no non-trivial primitive
solution $(a,b,c)\in\Z^3$ satisfying
\[
 r\mid a+b,\quad \text{ and } \quad 2\nmid c.
\]
\end{theorem}

Using terminology analogous to that introduced by Darmon for signature
$(p,p,r)$, we refer to the condition $r\mid a+b$, or equivalently $r\mid c$,
as the \emph{first case} for signature
$(r,r,p)$. The restriction $2\nmid c$ can easily be removed for concrete values of~$r$ by combining with the results of Freitas and Mocanu~\cite{FreitasMocanuEven}.
\begin{corollary}\label{cor:both-parities}
Let $r \in \calL$. If $r$ is as listed in electronic resources for \cite{FreitasMocanuEven} then, for all sufficiently large primes~$p$, equation~\eqref{main-equ:other} has
no non-trivial primitive first case solutions.
There are exactly $143$ such primes $r\in\calL$.
In particular, this holds for
\[
r\in\{
5,11,13,19,37,53,59,61,67,83,101,107,131,139,149
\}.
\]

\end{corollary}
\begin{proof}
For even~$c$, this follows from~\cite[Corollary~1.5]{FreitasMocanuEven}; note that for $r$ explicitly listed in the above statement
this originally follows from~\cite[Corollary~8]{MocanuRRP}. For odd $c$ it follows from Theorem~\ref{main-asymptotic-complete}.
\end{proof}

Let us summarize the main steps of the proof of Theorem~\ref{main-asymptotic-complete}.

{\bf Modular machinery.} Following~\cite{xhyper_vol1_published},
to a putative solution of~\eqref{main-equ:other} with odd $c$,
we attach a Frey variety
$\widetilde{J_r}:=\widetilde{J_r}(a,b)$ due to Kraus. For sufficiently large~$p$, modularity,
irreducibility and level lowering give a Hilbert newform~$g$
over~$K$, of parallel weight~$2$, trivial character, field of coefficients $\Q_g = K$ and level
$2^2\Fq_r^t$ with $t=1$ if $r \mid a+b$ and $t=2$ otherwise,
with a mod~$p$ representation isomorphic to that of
$\widetilde{J_r}$. Here~$\Fq_r \mid r$ denotes the unique prime in $K$ above~$r$. We call such a form~$g$ an {\it obstructing form}. 
At this point, a standard application of the modular method requires computing the
spaces of Hilbert newforms over~$K$, quickly becoming impractical with growing~$r$ (e.g., \(r > 11\)). 

{\bf Mod~$p$ to mod~$r$ switch.} 
We study the residual \(G_K\)-representation $\rhobar_{g,\fp_r}$ attached to~$g$ where $\Fp_r = \Fq_r$ (we use a different notation here for a reason explained in Section~\ref{s:summary}) and~\(G_K\) denotes the absolute Galois group of~\(K\). If this representation is irreducible, we show that it descends to~$G_\Q$ and using propagation of the inertial types we determine that its Serre level is~$2$.
By Serre's Conjecture, a cyclotomic twist of this representation arises from a classical newform~$f$ of level~$2$ and even weight at most~$r+1$.
Finally, using the mod~$p$ congruence between $g$ and~$\widetilde{J}_r$
and the fact that the mod~$\fp_r$ representation of $\widetilde{J}_r$ arises in the Legendre family, we obtain explicit constraints on the Fourier coefficients of~\(f\). These constraints are checked by computing newforms over $\F_r$, revealing that they are never satisfied. We conclude that $\rhobar_{g,\fp_r}$ is reducible. This procedure, which we call \emph{Legendre descent}, is the main novelty of the paper.

{\bf Non existence of certain Kummer extensions.} To obtain the final contradiction we generalize Darmon's \cite[Proposition 3.20]{DarmonDuke} and make it more flexible by removing the class group assumption. Indeed, knowing that $\rhobar_{g,\Fp_r}$ is reducible, we first show that its semisimplification
is $1\oplus\chi_r|_{G_K}$, where~\(\chi_r\) denotes the mod~\(r\) cyclotomic character. Secondly, we show there is a  $G_K$-stable lattice for $\rho_{g,\fp_r}$ giving a
nonsplit extension after reduction which is split at~$\Fq_r$ and ramified at~$2$.
Since~$2$ is inert in~$K$, a Kummer norm argument excludes this
extension under the condition $2^{r-1}\not\equiv1\pmod{r^2}$.
Since every prime in~$\calL$ satisfies this condition, we obtain a contradiction.

{\bf AI disclosure.}
The main results in this paper were initially obtained without AI tools for all $r < 150$. Afterwards, GPT-6-Astra was used to assist in optimizing mathematical arguments including the computational improvements of Appendix~\ref{app:finite-computation} leading to the inclusion of many more values of~$r$. Astra was also used to help review and finalize the manuscript as well as write {\tt Magma} code.

%%%%%%%%%%%
\section{The Frey abelian variety} \label{s:summary}
%%%%%%%%%%%

Let \(r \geq 5\) be a prime and write $\omega_j = \zeta_r^j + \zeta_r^{-j}$ for $j \in \Z$ where $\zeta_r$ is a fixed primitive $r$-th root of unity. Let $K = \Q(\omega_1) = \Q(\zeta_r)^+$ be the maximal totally real subfield of~$\Q(\zeta_r)$
and write~\(\calO_K\) for its ring of integers of~$K$. Consider the polynomial
\begin{equation*}
h(x) = \prod_{j=1}^{\frac{r-1}{2}} (x - \omega_j) \in \Z[x].
\end{equation*}
%Note that $h\in \Z[x]$ is monic of degree~$(r - 1)/2$.
Let $a,b$ be coprime integers such that~$a^r+b^r \not = 0$. If~\(a b \neq 0\), we let $C_r(a,b)$ be the hyperelliptic curve of genus $(r-1)/2$ constructed by Kraus. Namely, we have
\begin{equation*}%\label{kraushyper}
C_r(a,b) \; : \; \; y^2 = (ab)^\frac{r-1}{2} x h \left(\frac{x^2}{ab} + 2 \right) + b^r - a^r.
\end{equation*}
For $ab =0$ coprimality gives $(a,b)=\pm(0,1)$ or~$\pm(1,0)$ and we set 
\begin{equation*}%\label{E:Jab=0}
C_r(a,b) \; : \; y^2=x^r+b^r-a^r. 
\end{equation*}
We let $J_r := \Jac(C_r(a,b))/K$ be the base change of the Jacobian of~\(C_r(a,b)\) to~$K$ and define 
\begin{align*}
  \widetilde{J_r} := \begin{cases}
  J_r \otimes \widetilde{\chi}_{r} & \text{ if } r \mid a + b, \\
  J_r & \text{ if } r \nmid a + b,
  \end{cases}
\end{align*}
where $\widetilde{\chi}_{r}$ is the Teichm\"uller lift of the mod~\(r\) cyclotomic character  considered as a quadratic character of~$G_K$. For a character $\chi : G_K \rightarrow \left\{ \pm 1 \right\}$, the notation $J_r \otimes \chi$ denotes the twist of~$J_r$ by~$\chi$, where $\chi$ twists by the automorphism $-1$ of $J_r$. This corresponds to twisting the hyperelliptic curve $C_r$ by $\chi$, where $\chi$ twists by the automorphism $-1$ of $C_r$, and taking its Jacobian.
The Jacobians~$J_r$ and $\widetilde{J_r}$ have dimension~\((r - 1)/2\) and, by \cite[Theorem~3.10]{xhyper_vol1_published}, are of $\GL_2(K)$-type. The compatible systems of  $G_K$-representations $\{ \rho_{{J_r},\lambda}\}$ and
$\{ \rho_{\widetilde{J_r},\lambda}\}$ associated with~$J_r$ and~$\widetilde{J_r}$, respectively, satisfy
\[
 \rho_{\widetilde{J_r},\lambda}\simeq
 \begin{cases}
  \rho_{J_r,\lambda}\otimes\widetilde\chi_r,& r\mid a+b,\\
  \rho_{J_r,\lambda},& r\nmid a+b,
 \end{cases}
\]
for any prime ideal~\(\lambda\) in the common field~$K$ of real multiplications.
As in \cite[Section~4]{xhyper_vol1_published}, since $K$ is both the field of definition of~$\widetilde{J_r}$ and its field of real multiplications,
we denote by~$\Fp_r$ the unique prime in $K$
above~$r$ when we think of~$K$ as the field of real multiplications, and we denote it by~$\Fq_r$ when we think of $K$ as the field of definition of~$\widetilde{J_r}$.
The following properties are established in \cite[\S 4.1 and~\S 5.2]{xhyper_vol1_published} assuming $ab \neq 0$:
\begin{enumerate}[label = (\roman*)]
\item \label{item:i} The representation~$\rhobar_{\widetilde{J_r},\Fp_r} : G_K \rightarrow \GL_2(\F_r)$ is absolutely irreducible and extends to~$G_\Q$;
\item \label{item:ii} The abelian variety~$\widetilde{J_r}/K$ is modular;
\item\label{item:iii} Assuming $a \equiv 0 \pmod 2, b \equiv 1 \pmod 4$, the conductor of  $\{ \rho_{\widetilde{J_r},\lambda}\}$ is $2^2\fq_r^t\n$ where $\n$ is the product of all prime ideals in~$K$ dividing~$a^r + b^r$ which are coprime to~$2r$; moreover, $t = 1$ if $r \mid a+b$ and $t = 2$ otherwise.
\item\label{item:iv} Assuming $a \equiv 0 \pmod 2, b \equiv 1 \pmod 4$, the inertial types of $\widetilde{J_r}$ at the primes $\fq_2 \mid 2$ in $K$
 are either all principal series or all supercuspidal induced from the quadratic unramified extension of $K_{\fq_2}$. Moreover, for all $\lambda \mid p \neq 2$ in $K$,
 we have $(\rho_{\widetilde{J_r},\lambda} \otimes \Qbar_p)_{I_{\fq_2}} \simeq \chi \oplus \chi^{-1}$ where $\chi : I_{\fq_2} \to \Qbar_p$ is a character of order~$r$.
\item\label{item:v} If $r \nmid a+b$,
 then the inertial type of $\widetilde{J_r}$ at~$\fq_r$ is either a principal series or  supercuspidal induced from the quadratic unramified extension of $K_{\fq_r}$. Moreover, in both cases, for all $\lambda \mid p \neq r$ in $K$,
 we have $(\rho_{\widetilde{J_r},\lambda} \otimes \Qbar_p)_{I_{\fq_r}} \simeq \chi \oplus \chi^{-1}$ where $\chi : I_{\fq_r} \to \Qbar_p$ is a character of order~$4$.

\end{enumerate}

From now on, assume that there exists an odd integer~\(c\) such that~\((a,b,c)\) is a non-trivial primitive solution to~\eqref{main-equ:other}. Then, \(a b\) is even and we may also assume that $a \equiv 0 \pmod 2$ and $b \equiv 1 \pmod 4$, at the expense of switching $a$ and $b$, and negating both $a$ and $b$. Moreover, we have that~\(r\) divides~\(c\) if and only if it divides~\(a + b\) \cite[Lemma~2.2]{DahmenSiksek}.

By \cite[Proposition~6.3]{xhyper_vol1_published} (which uses~\ref{item:iii}-\ref{item:iv}), there exists a constant $B_1(r)$, depending only on $r$, such that, if $p > B_1(r)$, then for all $\Fp \mid p$ in $K$, the residual representation~$\rhobar_{J_r,\Fp}$ is absolutely irreducible.

From now on, we always assume~\(p > B_1(r)\).
Therefore,~\(\rhobar_{\widetilde{J_r},\Fp}\) is also absolutely irreducible and, by \cite[Theorem~8.3]{xhyper_vol1_published} and \cite[Corollary~8.7]{xhyper_vol1_published}, we have
\begin{equation}
\label{main-modp-isom_r2}
  \rhobar_{\widetilde{J_r},\Fp} \simeq \rhobar_{g,\mathfrak{P}}
\end{equation}
for some Hilbert newform $g$ of parallel weight $2$, trivial character, and level $2^2 \Fq_r^2$ or $2^2 \Fq_r$ accordingly as $r \nmid c$ or $r \mid c$, respectively, where $\Fp \mid p$ is a prime of $K$ and $\mathfrak{P} \mid p$ is a prime of the field of coefficients $\Q_g$ of $g$. Moreover, \ref{item:iv} gives~$K\subseteq\Q_g$: the inertial type at the primes above~$2$ is the sum of a character of order~$r$ and its inverse, so the inclusion follows from~\cite[Proposition~8.4]{xhyper_vol1_published}. By replacing~\(g\) with a Galois conjugate if necessary, we can assume~\(\mathfrak{P}\cap\calO_K = \Fp\).

In the rest of the paper, we will narrow down the possibilities for~$g$ leading to a contradiction to the isomorphism~\eqref{main-modp-isom_r2} in the case $r \mid c$.

%%%%%%%%%%%
\section{Properties of the obstructing forms~$g$}
\label{s:towards_asymptotic}
%%%%%%%%%%%

Let $\fq \neq \fq_r$ be a prime in $K$ and $\Frob_\fq \in G_K$ a Frobenius element at~$\fq$.
When \(\Fq\) is a prime of good reduction for $J_r$, it is also a prime of good reduction for~$\widetilde{J_r}$, and we  define
\[
a_\Fq(J_r): = \Trace( \rho_{{J_r},\lambda}(\Frob_\Fq))
\]
and
\[
a_\Fq(\widetilde{J_r}): = \Trace( \rho_{\widetilde{J_r},\lambda}(\Frob_\Fq))
 =\begin{cases}
 \widetilde\chi_r(\Frob_\fq)a_\Fq(J_r),&r\mid a+b,\\
 a_\Fq(J_r),&r\nmid a+b.
 \end{cases}
\]
In particular, $a_\Fq(\widetilde{J_r})=\pm a_\Fq(J_r)$. Here~\(\lambda \nmid \Norm_{K/\Q}(\fq)\) is any prime in~\(K\) viewed as the common field of real multiplications. We also recall from~\cite[Lemma~3.12]{xhyper_vol1_published} that~\(a_\Fq(J_r)\), and hence~\(a_\Fq(\widetilde{J_r})\), belongs to~\(K\).

Similarly, for any prime $\fq$ not dividing the level of~$g$, we define
$$a_\Fq(g): = \Trace( \rho_{g,\lambda}(\Frob_\Fq)),$$
where \(\lambda \nmid \Norm_{K/\Q}(\fq)\) is any prime
in~$\Q_g$.

\begin{lemma}\label{lem:largep1}
Let~\(q \neq 2, r\) be a prime number. There exists a constant~\(C_1(q,r) \ge B_1(r)\), depending only on~\(q\) and~\(r\), such that the following holds.

If \(p > C_1(q,r)\), then~\(q \nmid c\) and, for every prime~\(\Fq \mid q\) in~\(K\) (necessarily of good reduction for~\(\widetilde{J_r}\)), we have~\(a_\Fq(\widetilde{J_r}) = a_\Fq(g)\).
\end{lemma}
\begin{proof}
Let us choose an embedding~\(\Q_g \hookrightarrow \Qbar\). Let~\(q \neq 2, r\) be a prime number. Consider a prime ideal~\(\Fq \mid q\) in~\(K\) and define the integer
\begin{equation*}
B_{\text{bad}} := \left|\Norm_{\Q_g/\Q}\left(a_\fq(g)^2 - (\Norm(\fq) + 1)^2\right)\right|,
\end{equation*}
which depends on~\(g\) and~\(q\). The Ramanujan conjecture for Hilbert modular forms~\cite{BlasiusHMFRam} gives
\begin{equation}\label{eq:Ramanujan}
\left|\tau(a_\fq(g))\right| \leq 2 \sqrt{\Norm(\Fq)},
\end{equation}
which is valid for any~\(\tau \in G_\Q\). Thus
\(B_{\text{bad}} \neq 0\) and we have the inequality
\begin{equation*}
B_{\text{bad}}
\leq \left(4 \Norm(\Fq) + (\Norm(\fq) + 1)^2 \right)^{[\Q_g : \Q]}.
\end{equation*}
For fixed~$r$, the possible forms~$g$ belong to the union of the two finite spaces of parallel weight~$2$, trivial character and levels $2^2\fq_r$ and $2^2\fq_r^2$. Hence $[\Q_g:\Q]$ is bounded in terms of~$r$, and~\(B_{\text{bad}}\) is bounded from above by a constant~\(C_{\text{bad}}(q,r)\) depending only on~\(q\) and~\(r\).

Assume now that $q \mid c$. Then $\rho_{\widetilde{J_r},\fp}$ is Steinberg at
all primes~$\fq \mid q$ in~$K$ by item~\ref{item:iii} above; moreover, the isomorphism~\eqref{main-modp-isom_r2} implies that
level lowering modulo~$\fp$ is occurring at~$\fq$  for~$\rho_{\widetilde{J_r},\fp}$. This implies the well known condition
\begin{equation*}%\label{eq:cong_bad}
a_\fq(g) \equiv \pm (\Norm(\fq)+1) \pmod{\mathfrak{P}}.
\end{equation*}
Hence~\(p \mid B_{\text{bad}}\) and we conclude that~\(p  \leq C_{\text{bad}}(q,r)\).

Assume now that~\(q \nmid c\). From item~\ref{item:iii}, we know that~\(\widetilde{J_r}\) has good reduction at all~\(\Fq \mid q\) in~$K$ and from~\eqref{main-modp-isom_r2} we get that
\begin{equation*}%\label{eq:cong_good}
a_\Fq(\widetilde{J_r}) \equiv a_\Fq(g) \pmod{\mathfrak{P}}.
\end{equation*}
In particular, \(p\) divides the integer
\begin{equation*}
B_{\text{good}} := \left|\Norm_{\Q_g/\Q}\left(a_\Fq(\widetilde{J_r}) - a_\Fq(g)\right)\right|
\end{equation*}
which depends on~\(g\) and~\(q\). The characteristic polynomial of~\(\Frob_\Fq\) acting on the $p$-adic Tate module~\(V_p(\widetilde{J_r}/K)\) of dimension~$r-1$
factors as
\[
\prod_{\tau \in \Gal(K / \Q)}(X^2 - \tau (a_\Fq(\widetilde{J_r})) X + \Norm(\Fq)),
\]
and, by the work of Weil, each of its roots has absolute value~\(\sqrt{\Norm(\Fq)}\). Therefore, we get the inequality~\(|\tau(a_\fq(\widetilde{J_r}))| \leq 2 \sqrt{\Norm(\Fq)}$, which is valid for any~\(\tau \in G_\Q\). Together with~\eqref{eq:Ramanujan},
we deduce that~\(B_{\text{good}} \leq (4\sqrt{\Norm(\Fq)})^{[\Q_g :\Q]}\).
As above, $[\Q_g :\Q]$ is bounded in terms of~$r$ using both possible levels, and therefore $B_{\text{good}}$ is bounded from above by a constant $C_{\text{good}}(q,r)$ depending only on~\(q\) and~\(r\).
In particular, if~\(p > C_{\text{good}}(q,r)\), then~\(B_{\text{good}} = 0\) and \(a_\Fq(\widetilde{J_r}) = a_\Fq(g)\).
The result now follows by taking
\[
C_1(q,r) := \max \left(B_1(r), C_{\text{bad}}(q,r), C_{\text{good}}(q,r) \right).
\]
\end{proof}
\begin{lemma}
 There is a constant~\(B_2(r) \ge B_1(r)\), such that, if~\(p > B_2(r)\), then~\(\Q_g = K\).
\end{lemma}

\begin{proof}
%Let us finally show that for~\(p\) large enough with respect to~\(r\) only we have~\(\Q_g = K\).
We have $K \subset \Q_g$ from Section~\ref{s:summary}. Suppose this containment is strict. As $g$ has trivial character, the field $\Q_g$ can be generated by the Hecke eigenvalues at prime ideals away from the level. Therefore, there is a prime ideal~\(\Fq\) of $K$ (depending on~\(g\)) above a rational prime $q$ such that $a_\Fq(g) \notin K$.
Recall  that~$a_\Fq(\widetilde{J_r}) = \pm a_\Fq(J_r)$ belongs to~$K$.
Thus~$a_\Fq(g) \neq a_\Fq(\widetilde{J_r})$.
Now let~\(C_1(q,r)\) be the constant given by Lemma~\ref{lem:largep1} applied to this specific~\(q\). If~\(p > C_1(q,r)\), then~\(a_\Fq(\widetilde{J_r}) = a_\Fq(g)\), a contradiction.
This shows that whenever~\(K \subsetneq \Q_g\), we must have~\(p \leq C_1(q,r)\). The result then follows by setting~\(B_2(r)\) to be the maximum of all such constants~\(C_1(q,r)\) where, for each of the finitely many possible forms~\(g\) (for fixed~$r$), we choose a prime ideal~\(\Fq\) as above and let~\(q\) be the unique rational prime below it.
\end{proof}

From now on, we always assume~\(p > B_2(r)\).
Therefore, by the previous results, the isomorphism~\eqref{main-modp-isom_r2} becomes
\begin{equation}
\label{main-modp-isom_r}
  \rhobar_{\widetilde{J_r},\Fp} \simeq \rhobar_{g,\Fp} \quad \text{ where } \quad \Q_g = K \quad \text{ and } \quad  \fp \mid p \text{ in } K.
\end{equation}
Recall that $\Fp_r$ is the unique prime ideal above~\(r\) in~\(\Q_g = K\) and consider the representation
\[
\rho_{g,\Fp_r} : G_K \rightarrow \GL_2(K_{\Fp_r}) \quad \text{ and } \quad \rhobar_{g,\Fp_r} : G_K \rightarrow \GL_2(\F_r),
\]
where the second is obtained by reduction from the first after choice of a stable lattice; the reduction is well defined up to semisimplification.

For $\sigma\in G_\Q$, we also denote by~$\sigma$ its restriction to~$K$. For $\tau\in G_K$, we define
\[
\rho_{g,\Fp_r}^\sigma(\tau):=\rho_{g,\Fp_r}(\sigma\tau\sigma^{-1})
\quad\text{and}\quad
\rhobar_{g,\Fp_r}^\sigma(\tau):=\rhobar_{g,\Fp_r}(\sigma\tau\sigma^{-1}).
\]
The isomorphism classes of these representations depend only on the image of~$\sigma$ in~$\Gal(K/\Q)$.

\begin{lemma}\label{lem:Qform-g}
There exists a constant~\(B_3(r) \ge B_2(r)\) such that the following holds.
Assume~\(p>B_3(r)\). Then, for every~\(\sigma\in G_\Q\) and every
prime~\(\Fq\nmid2r\) of~\(K\),
\begin{equation}\label{eq:Qform-g}
 \sigma\bigl(a_\Fq(g)\bigr)=a_{\sigma(\Fq)}(g).
\end{equation}
Moreover, we have
\begin{equation}\label{eq:Qform-rep}
 \rho_{g,\Fp_r}^{\sigma}\simeq{}^{\sigma}\rho_{g,\Fp_r},
\end{equation}
where
\({}^{\sigma}\rho_{g,\Fp_r}\) is obtained by applying~\(\sigma\) to the
coefficients.
In particular,
\[
 a_\Fq(g)\equiv a_{\sigma(\Fq)}(g)\pmod{\Fp_r},
\]
and hence~\(\rhobar_{g,\Fp_r}\) and~\(\rhobar_{g,\Fp_r}^{\sigma}\)
have the same trace functions.
\end{lemma}
\begin{proof}
By~\cite[Lemma~3.12]{xhyper_vol1_published}, the variety~\(J_r\) satisfies the $\Q$-form relation
 $\sigma\bigl(a_\Fq(J_r)\bigr)
   =a_{\sigma(\Fq)}(J_r)$
which is preserved by the quadratic cyclotomic twist defining~\(\widetilde{J_r}\), therefore
\[
 \sigma\bigl(a_\Fq(\widetilde{J_r})\bigr)
   =a_{\sigma(\Fq)}(\widetilde{J_r}).
\]
Fix one of the finitely many possible obstructing forms~\(g\). Assume \eqref{eq:Qform-g} fails for~$g$.
Choose~\(\sigma\) and
~\(\Fq\nmid2r\) for which the relation fails, and let~\(q\) be the rational prime
below~\(\Fq\). For all primes~\(p>C_1(q,r)\), Lemma~\ref{lem:largep1} gives
\[
 a_\Fq(g)=a_\Fq(\widetilde{J_r}),\qquad
 a_{\sigma(\Fq)}(g)=a_{\sigma(\Fq)}(\widetilde{J_r}),
\]
contradicting the $\Q$-form relation for $\widetilde{J_r}$. Since there are only finitely many
possible~\(g\) for fixed~\(r\), taking the maximum of these finitely
many bounds, together with~\(B_2(r)\), proves~\eqref{eq:Qform-g}.

For~\eqref{eq:Qform-rep}, the trace of~\(\rho_{g,\Fp_r}^{\sigma}\) at
\(\Frob_\Fq\) is~\(a_{\sigma(\Fq)}(g)\), whereas the trace of
~\({}^{\sigma}\rho_{g,\Fp_r}\) is~\(\sigma(a_\Fq(g))\). Their determinants
are both the~\(r\)-adic cyclotomic character. Thus~\eqref{eq:Qform-g}, combined with
Chebotarev and Brauer--Nesbitt give
\eqref{eq:Qform-rep}. Since~\(\Fp_r\) is the unique prime of~\(K\) above
~\(r\), and~\(\Gal(K/\Q)\) acts trivially on its residue field~\(\F_r\),
reducing~\eqref{eq:Qform-g} modulo~\(\Fp_r\) gives the final assertion.
\end{proof}

\begin{remark}
Note that in all previous lemmas, we are not assuming that~\(\rhobar_{g, \Fp_r}\) is irreducible.
\end{remark}

%%%%%%%%%%%
\section{The local representations of~$g$ at~$2$ and~$r$}
%%%%%%%%%%%

%%%%%%%%%%%
\subsection{Propagation of inertial types}
%%%%%%%%%%%

A key idea in Darmon's program
is the propagation of modularity among the Frey abelian varieties attached to the different signatures of the GFE. This idea of propagating certain properties through congruences is very powerful. For example, when studying the
equation~$x^7+y^7=3z^p$
in~\cite{xhyper_vol2}, we have `propagated the coefficient field' to the forms obstructing the elimination step, allowing us to reduce the required computations from weeks to minutes.
This relied on an application of refined level lowering through~\cite[Theorem~8.3]{xhyper_vol1_published}, which in turn relies on a very powerful modularity lifting theorem of Breuil--Diamond. All these mentioned results are global in nature. In Proposition~\ref{prop:residual-inertial} below, we will give a local proof of propagation of inertial types which we use to study the representations of obstructing forms below. 

We first need the follow auxiliary lemma.

\begin{lemma}\label{lem:levelLower}
Let $K$ be a totally real field, and $\Fq$ a prime in~$K$. Let $f$ be a Hilbert newform
over~\(K\) with parallel weight 2 and trivial character. Assume that the inertial type of $f$ at~$\fq$ is Steinberg. Then, $\rhobar_{f,\lambda}$ can be unramified at~$\fq$ only for finitely many primes $\lambda \in \Q_f$.
\end{lemma}
\begin{proof} Let $\calN$ denote the level of~$f$. For a contradiction,
assume that $\rhobar_{f,\lambda}$ is unramified at~$\fq$ for infinitely many~$\lambda$ in $\Q_f$.
From this set of $\lambda's$ we exclude the finitely many~$\lambda$ for which $\rhobar_{f,\lambda}$ might be reducible.
For each of the infinitely many remaining~$\lambda$, level lowering results give that $\rhobar_{f,\lambda} \simeq \rhobar_{f',\lambda'}$ where $f'$ is a Hilbert newform over $K$
of level $\calN/\fq$, parallel weight 2 and trivial character. Since there are only finitely many possibilities for~$f'$, we conclude that for at least one $f'$ there is an infinite sequence of ideals $\lambda_n \in \Q_f$ of increasing norm
such that $\rhobar_{f,\lambda_n} \simeq \rhobar_{f',\lambda_n'}$ for some $\lambda_n' \in \Q_{f'}$. Finally, for each prime $\calQ \nmid \calN$, there is a large enough~$n$ such that the previous isomorphism together with the bound~\eqref{eq:Ramanujan} implies
$a_{\calQ}(f) = a_{\calQ}(f')$. This implies that the compatible system of Galois representations attached to~$f$ is isomorphic to the one attached to~$f'$, a contradiction with the fact that these systems have different conductors, namely the levels of $f$ and $f'$.
\end{proof}

\begin{proposition}
\label{prop:residual-inertial}
Let $K$ be a totally real field, and $\Fq$ a prime in~$K$. Consider two Hilbert newforms~\(h, g\) over~\(K\) of parallel weight 2, trivial character, and inertial types  $\tau_h, \tau_g$ at~$\fq$. Let
$\calN_g$ be the level of~$g$ and $p \nmid \Norm(\fq)$ be a rational prime.
Assume the following:
\begin{enumerate}[label=(\alph*)]
\item\label{item:(a)}  $\tau_h$  is either supercuspidal or principal series;
\item\label{item:(b)} \(\Q_h = \Q_g = M\) for some number field $M$;
\end{enumerate}
Then, there is a constant $B$, depending only on $\calN_g$ and~\([M : \Q]\), such that the following holds. Suppose that $p > B$ and the following two additional conditions hold:
\begin{enumerate}[resume*]
\item\label{item:(c)} $\rhobar_{g,\Fp}$ is irreducible, where $\fp \mid p$ is a prime in~$M$;

\item\label{item:(d)} \(\rhobar_{h,\Fp}|_{I_\Fq} \simeq \rhobar_{g,\Fp}|_{I_\Fq}\).
\end{enumerate}
Then, we have
\begin{enumerate}[label=(\roman*)]
\item\label{ccl:i} $\rho_{g,\Fp}(I_\Fq)$ is finite;

\item\label{ccl:ii} \((\rho_{h,\Fp} \otimes \Qbar_p)|_{I_\Fq} \simeq (\rho_{g,\Fp} \otimes \Qbar_p)|_{I_\Fq}\);

\item\label{ccl:iii} If ~\(\rhobar_{h,\Fp}|_{D_\Fq} \simeq \rhobar_{g,\Fp}|_{D_\Fq}\), then $\tau_h$ is principal series if and only if~$\tau_g$ also is and $\tau_h$ is supercuspidal  induced from the unramified quadratic extension of~$K_{\fq}$ if and only if~$\tau_g$ also is.
\end{enumerate}
\end{proposition}
\begin{proof} Assumption~\ref{item:(a)} is equivalent to
$\rho_{h,\fp}(I_\fq)$ being finite, say of order~$n$.
This implies that~$\zeta_{n'} + \zeta^{-1}_{n'}\in M$ for some~$n'$ which grows with $n$. Indeed, if $\tau_h$ is a principal series or supercuspidal induced from the unramified extension of~$K_\fq$, this follows directly from \cite[Proposition~8.4]{xhyper_vol1_published} with $n'=n$; if $\tau_h$ is supercuspidal induced from a quadratic ramified extension~$F/K_\fq$, then $\tau_h|_{I_F} \simeq \delta \oplus \delta^{-1}$ for $\delta$ a character of order $n/2$ and the same proof as in {\it loc. cit.} applies, yielding the conclusion for $n'=n/2$; finally, note that if $\tau_h$ is exceptional then the image of inertia has bounded order, so this discussion does not apply.
We conclude that there is an upper bound $B_1(M)$ for  $\#\rho_{h,\fp}(I_\fq)$ that depends only on~$[M:\Q]$.

From now on we assume $p > B_1(M)$.

Suppose that $\rho_{g,\Fp}(I_\Fq)$ is infinite. Thus $\tau_g$ is
Steinberg or a twist of Steinberg, where the twist is at most quadratic on inertia.
 So, after replacing both $h$ and~$g$ by their quadratic twists by an appropriate global character, we can assume that $v_{\fq}(\calN_g)=1$ and~\ref{item:(a)}--\ref{item:(d)} still hold. 

There are only finitely many quadratic characters of $I_\Fq$ which can
occur. For each of them, fix a global quadratic character having the prescribed restriction to~$I_\Fq$ and ramified, away from~$\fq$, at at
most one additional finite prime. It follows that the level of the twisted form belongs to a finite
set $\mathcal S(\calN_g)$ depending only on~$\calN_g$

Moreover,
$\rho_{g,\Fp}|_{I_\Fq}\simeq \left(\begin{smallmatrix} 1 & * \\ 0 & 1 \end{smallmatrix}\right)$
and, applying Lemma~\ref{lem:levelLower} to~$g$ and~$\fq$, there is a constant $B(g)$ such that,
if $p > B(g)$ then $\rhobar_{g,\Fp}|_{I_\Fq}\simeq \left(\begin{smallmatrix} 1 & * \\ 0 & 1 \end{smallmatrix}\right)$ has order~$p$, contradicting~\ref{item:(d)} because $p > B_1(M)$.
Let $B_2(\calN_g,M)$ be the maximum of $B_1(M)$ and the constants $B(g')$,
where $g'$ runs through all newforms in the finitely many spaces of
parallel weight~$2$ and trivial character whose levels belong to
$\mathcal S(\calN_g)$. Then, for $p>B_2(\calN_g,M)$,
conclusion~\ref{ccl:i} holds.

From now on assume $p>B_2(\calN_g,M)$. By~\ref{ccl:i}, both
$\rho_{h,\Fp}(I_\Fq)$ and $\rho_{g,\Fp}(I_\Fq)$ are finite. The argument
used above to define $B_1(M)$ applies to both representations, and hence both have order of inertia bounded by $B_1(M)<p$.

Let $u\in I_\Fq$. Since both representations have determinant~$1$ on
inertia, the eigenvalues of $\rho_{h,\Fp}(u)$ and
$\rho_{g,\Fp}(u)$ are respectively of the form
$\{\zeta,\zeta^{-1}\}$
and
$\{\xi,\xi^{-1}\}$
where $\zeta$ and~$\xi$ are roots of unity of order prime to~$p$.
Assumption~\ref{item:(d)} implies that the reductions of the two
characteristic polynomials are equal. Hence
$\{\bar\zeta,\bar\zeta^{-1}\}
=
\{\bar\xi,\bar\xi^{-1}\}$.
Reduction is injective on roots of unity of order prime to~$p$, so
$\{\zeta,\zeta^{-1}\}
=
\{\xi,\xi^{-1}\}.
$
It follows that
\[
\Tr\rho_{h,\Fp}(u)=\Tr\rho_{g,\Fp}(u)
\]
for every $u\in I_\Fq$. Since both representations have finite image on
inertia, they are semisimple there, and equality of their characters gives
\[
(\rho_{h,\Fp}\otimes\Qbar_p)|_{I_\Fq}
\simeq
(\rho_{g,\Fp}\otimes\Qbar_p)|_{I_\Fq},
\]
proving~\ref{ccl:ii}.

The previous isomorphism implies that
$\rhobar_{h,\Fp}|_{D_\Fq}$ and $\rhobar_{g,\Fp}|_{D_\Fq}$ become
unramified over the same extensions of~$K_\fq$.
By conclusion~\ref{ccl:ii},
$\#\rho_{h,\Fp}(I_\Fq)=\#\rho_{g,\Fp}(I_\Fq)<p$.
Since the kernel of reduction
$\GL_2(\calO_{\Qbar_p})\to\GL_2(\Fbar_p)$ is a pro-$p$ group,
reduction is injective on both finite inertia images. Hence the
characteristic zero representations
$\rho_{h,\Fp}|_{D_\Fq}$ and $\rho_{g,\Fp}|_{D_\Fq}$ also become
unramified over the same extensions of~$K_\fq$.
It is well known that $\tau_h$ is a principal series if and only if one of
those extensions is abelian. Hence $\tau_h$ is a principal series if and
only if $\tau_g$ is. If this is not the case, both types are supercuspidal.
In this case, $\tau_h$ is induced from the unramified quadratic extension
$U/K_\fq$ if and only if one of those extensions is dihedral and
contains~$U$. Applying the same criterion to~$\tau_g$ yields
conclusion~\ref{ccl:iii}.
The result follows by taking $B=B_2(\calN_g,M)$. 
\end{proof}
\begin{remark}
Observe that in the previous proof, having $p>B_1(M)$ suffices to
obtain~\ref{ccl:iii} if we know in advance that $\tau_g$ is either
principal series or supercuspidal.
\end{remark}

In the following two subsections, we apply the previous results to study the residual representation~\(\rhobar_{g,\Fp_r}\) locally at~\(2\) and~\(\Fq_r\).

%%%%%%%%%%%
\subsection{The local representation at~$2$} 
%%%%%%%%%%%

Recall that $2 \nmid a+b$.
It follows from Proposition~\ref{prop:residual-inertial} and~\ref{item:iv} that, after enlarging~$p$ if needed,
for all primes $\fq_2 \mid 2$ in $K$ and all $\lambda \mid p \neq 2$, we have 
\begin{equation}\label{eq:type-at-two}
 \left.(\rho_{g,\lambda}\otimes\Qbar_p)\right|_{I_{\Fq_2}}
 \simeq \theta\oplus\theta^{-1}, 
\end{equation}
where $\theta$ is a character of 
$I_{\fq_2}$ of order $r$. 

We will now take $\lambda = \fp_r$ and study inertia after reduction mod~$\Fp_r$.
\begin{lemma}\label{lem:torsion}
Let $T\in\GL_2(K_{\Fp_r})$ have eigenvalues
$\zeta_r^a,\zeta_r^{-a}$ with $r\nmid a$.  On every
$T$-stable $\calO_{K_{\Fp_r}}$-lattice, its reduction is a non-trivial
unipotent of order~$r$.
\end{lemma}
\begin{proof}
The matrix that diagonalises $T$ over $\Q_r(\zeta_r)$ also diagonalizes $T-I$. 
Therefore,
with the valuation normalized on~$K_{\Fp_r}$, we have
\[
 v_{\Fp_r}(\det(T-I))
 =v_{\Fp_r}(2-\zeta_r^a-\zeta_r^{-a})=1.
\]
Indeed, $(1-\zeta_r^a)(1-\zeta_r^{-a})$ has valuation~$2$ in
$\Q_r(\zeta_r)$, which is ramified of degree~$2$ over~$K_{\Fp_r}$.
If $T$ reduced to the identity, every entry of $T-I$ in a lattice basis
would be divisible by a uniformizer, and the displayed determinant would
have valuation at least~$2$, a contradiction. 
The characteristic polynomial of $T$ reduces to
$(X-1)^2$, so the non-trivial reduction is unipotent of order~$r$.
\end{proof}

\begin{corollary}\label{cor:all-lattices}
Every reduction~$\rhobar_{g,\Fp_r}$ obtained from a $G_K$-stable lattice
is ramified at every prime above~$2$, with conductor exponent~$1$.
\end{corollary}
\begin{proof}
Apply Lemma~\ref{lem:torsion} to a generator of the order~$r$ tame inertia
in~\eqref{eq:type-at-two}.  The reduction is a non-trivial unipotent, and
hence has a one dimensional space of inertia invariants.
\end{proof}

\subsection{The local representation at~$\Fq_r$}

Here we have two cases depending on whether $(a,b,c)$ is a first or second case solution.

From~\eqref{main-modp-isom_r2} and the text that follows it, we know that
if $r\mid a+b$, then $g$ is Steinberg at~$\Fq_r$.
This implies that its $\Fp_r$-adic representations satisfies
\begin{equation}\label{eq:Steinberg-r}
 \rho_{g,\Fp_r}|_{G_{K_{\Fq_r}}}\simeq
 \delta\otimes\begin{pmatrix}\omega_r&*\\0&1\end{pmatrix},
 \qquad \delta\text{ unramified},\qquad \delta^2=1,
\end{equation}
where $\omega_r$ is the $r$-adic cyclotomic character.  In particular, 
\begin{equation}
    \label{eq:steinberModr}
\left(\rhobar_{g,\Fp_r}|_{G_{K_{\Fq_r}}}\right)^{ss}  \simeq 
\overline{\delta} \oplus \overline{\delta} \cdot \chi_r|_{G_{K_{\fq_r}}}. 
\end{equation}

If $r \nmid a+b$, then, after enlarging~$p$ if needed, it follows from Proposition~\ref{prop:residual-inertial} and~\ref{item:v} that for all primes 
$\lambda \mid p \neq r$, we have 
\begin{equation}\label{eq:type-at-r}
 \left.(\rho_{g,\lambda}\otimes\Qbar_p)\right|_{I_{\Fq_r}}
 \simeq \eta\oplus\eta^{-1} 
\end{equation}
where $\eta$ is a character of 
$I_{\fq_r}$ of order $4$.

%%%%%%%%%%%
\section{The residual representation of $g$ in characteristic~$r$}\label{s:rhobar_g_p_r}
%%%%%%%%%%%

We come back to the setting of Sections~\ref{s:summary} and~\ref{s:towards_asymptotic}. In particular, \(g\) denotes an obstructing form associated with a primitive and non-trivial solution~\((a,b,c)\) of~\eqref{main-equ:other}. We also assume here that~\(p > B_3(r)\).

In the following sections we will show that the residual representation
$\rhobar_{g,\Fp_r}$ is reducible. Once that is achieved, then the following description applies.

\begin{proposition}\label{prop:refined-reducibility}
%For $p$ sufficiently large, 
If~$\rhobar_{g,\Fp_r}$ is reducible, then~\(\rhobar_{g,\Fp_r}^{\mathrm{ss}}\simeq1\oplus\chi_r|_{G_K}\).
\end{proposition}

\begin{proof}
Suppose that~\(\rhobar_{g,\Fp_r}\) is reducible and write
\(\rhobar_{g,\Fp_r}^{ss}=\theta_1\oplus\theta_2\), where
\(\theta_1,\theta_2:G_K\to\F_r^\times\) are characters. Since the level
of~\(g\) is \(2^2\Fq_r\) or \(2^2\Fq_r^2\), the characters~\(\theta_i\)
are unramified away from~\(2\) and~\(\Fq_r\). By
Corollary~\ref{cor:all-lattices}, their restrictions to inertia at the
primes above~\(2\) are trivial. Thus, \(\theta_1\) and~\(\theta_2\) are
unramified away from~\(\Fq_r\).

Let~$\sigma\in G_\Q$ restrict to a generator of~$\Gal(K/\Q)$. By
Lemma~\ref{lem:Qform-g}, we have
\[
 \theta_1+\theta_2=\theta_1^\sigma+\theta_2^\sigma.
\]
By linear independence of characters, \(\Gal(K/\Q)\) acts on the
two-element set~\(\{\theta_1,\theta_2\}\).

Suppose first that this action is trivial. Then each~\(\theta_i\) is
\(\Gal(K/\Q)\)-invariant. In particular, \(N_i := \ker\theta_i\) is an open normal subgroup of~\(G_\Q\). Since~\((G_\Q / N_i) / (G_K / N_i) \simeq \Gal(K / \Q)\) is cyclic, it follows from~\cite[Ch.~III, Thm.~2.14]{Feit}, applied over~\(\Fbar_r\) that~\(\theta_i\) extends to a character~\(\eta_i : G_\Q \to \Fbar_r^\times\).
Since~\(K/\Q\) is unramified away from~\(r\), the characters~\(\eta_i\)
are also unramified away from~\(r\), and hence, by Kronecker--Weber, are
powers of the mod~\(r\) cyclotomic character. Write
\(\eta_1=\chi_r^a\) and~\(\eta_2=\chi_r^b\). We have
\[
 \det\rhobar_{g,\Fp_r}
 =\chi_r|_{G_K}
 =\theta_1\theta_2
 =(\chi_r|_{G_K})^{a+b}.
\]
Since~\(\chi_r|_{G_K}\) is quadratic, \(a+b\) is odd. Thus one of~\(a,b\)
is even and the other is odd, and therefore
\(\rhobar_{g,\Fp_r}^{ss}\simeq1\oplus\chi_r|_{G_K}\).

It remains to rule out a non-trivial action on
\(\{\theta_1,\theta_2\}\). Such an action gives a quotient of order~\(2\)
of~\(\Gal(K/\Q)\), and hence can occur only when \(r\equiv1\pmod4\).
Let~\(L\) be the fixed field of its kernel. Then
\(L=\Q(\sqrt r)\), and~\(\theta_1\) is invariant under
\(\Gal(K/L)\). As above, since $K/L$ is cyclic, \(\theta_1\) extends to a character $\widetilde\theta_1:G_L\to\Fbar_r^\times$. Let
\(\rho=\Ind_{G_L}^{G_\Q}\widetilde\theta_1\). Since the non-trivial
element of~\(\Gal(L/\Q)\) exchanges the two constituents, we have
\[
 \rho|_{G_K}
 \simeq\theta_1\oplus\theta_1^\sigma
 =\theta_1\oplus\theta_2
 =\rhobar_{g,\Fp_r}^{ss}.
\]
It follows that~\(\rho\) is odd, since complex conjugation belongs
to~\(G_K\). Moreover, \(\rho\) is irreducible, since
\(\theta_1\neq\theta_1^\sigma\), and it is unramified away from~\(r\).
Thus~\(\rho\) is an odd irreducible representation of Serre level~\(1\)
which is bad dihedral with real quadratic field~\(\Q(\sqrt r)\).
By~\cite[Remark~5]{DPSerre}, this forces \(r\equiv3\pmod4\), a
contradiction.
\end{proof}

\begin{remark}
In the first case \(r\mid a+b\), the bad dihedral argument is not
needed. Indeed, the local 
description~\eqref{eq:steinberModr} 
shows that
one of the two residual characters is unramified at~\(\Fq_r\), whereas
the other has non-trivial quadratic restriction to inertia. Since
\(\Fq_r\) is the unique prime of~\(K\) above~\(r\), this distinction is
preserved by~\(\Gal(K/\Q)\). Hence the two characters cannot be
exchanged, and the action of~\(\Gal(K/\Q)\) on
\(\{\theta_1,\theta_2\}\) is automatically trivial.
\end{remark}

Let $V_{g,\Fp_r}$ be the 2-dimensional $K_{\Fp_r}$-vector space
underlying~$\rho_{g,\Fp_r}$.

\begin{lemma}\label{lem:two-lattices}
Suppose that
$\rhobar_{g,\Fp_r}^{\mathrm{ss}}\simeq 1\oplus\chi_r|_{G_K}$.
Then there is a $G_K$-stable $\calO_{K_{\Fp_r}}$-lattice $\Lambda\subset V_{g,\Fp_r}$ whose reduction satisfies
\[
 \rhobar_{\Lambda}\simeq
 \begin{pmatrix}1&*\\0&\chi_r\end{pmatrix}.
\]
This representation is nonsplit and ramified at every prime of $K$ above~$2$.
\end{lemma}
\begin{proof}
Let $\pi$ be a uniformizer of $\calO_{K_{\Fp_r}}$ and let $M$ be a stable lattice.
By Corollary~\ref{cor:all-lattices}, its reduction is ramified at every prime above~$2$. As both constituents are unramified there, $M/\pi M$ is nonsplit. If its invariant line has character~$1$, take $\Lambda=M$.

Otherwise let $D\subset M/\pi M$ be its invariant line of character~$\chi_r$ and let $\Lambda$ be the inverse image of~$D$ in~$M$. We have~\(\pi M \subset \Lambda \subset M\). Moreover, multiplication by~$\pi$ identifies $M/\Lambda$ with~\(\pi M / \pi \Lambda\) and by construction~$\Lambda/\pi M\simeq D$. Consequently, we obtain the following exact sequence
\[
0 \rightarrow M /\Lambda \xrightarrow{\times \pi} \Lambda / \pi \Lambda \rightarrow D \rightarrow 0.
\] 
We have~\(M /\Lambda \simeq (M / \pi M)/D\) and hence~\(M / \Lambda\) is a one-dimensional \(\F_r\)-vector space on which~\(G_K\) acts trivially since \(G_K\) acts on~\(D\) through~\(\chi_r\) and~\(\det \rhobar_M= \chi_r\). Another application of Corollary~\ref{cor:all-lattices} guarantees that this new extension is nonsplit.
\end{proof}

\begin{remark}
Unlike the proof of~\cite[Proposition~2.1]{Ribet}, the preceding argument does not require the irreducibility of~\(\rho_{g, \Fp_r}\). Indeed, Corollary~\ref{cor:all-lattices} ensures that the reduction of every \(G_K\)-stable lattice is nonsplit.
\end{remark}

%%%%%%%%%%%
\section{Legendre descent}\label{s:Legendre}
%%%%%%%%%%%

We keep the previous notation and assumptions. 
%of Section~\ref{s:towards_asymptotic} and assume that~$p$ is sufficiently large.  

In Section~\ref{s:rhobar_g_p_r}, we studied 
$\rhobar_{g,\fp_r}$ under the assumption that it is reducible. In this section, we introduce the method of Legendre descent that will allow us to prove that 
$\rhobar_{g,\fp_r}$ cannot be irreducible.
It essentially consists of transferring the mod~$p$ information about Hilbert newforms given by~\eqref{main-modp-isom_r} to mod~$r$ information about certain  classical modular forms.   

%%%%%%%%%%%
\subsection{Descent}
%%%%%%%%%%%
Assume that $\rhobar_{g,\Fp_r}$ is irreducible. Then it is absolutely irreducible, because $K$ is totally real and 
$\rhobar_{g,\Fp_r}$ is an odd representation.
By Lemma~\ref{lem:Qform-g}, the representations
$\rhobar_{g,\Fp_r}$ and $\rhobar_{g,\Fp_r}^{\sigma}$ have the same traces
for every $\sigma\in G_\Q$, therefore~$\rhobar_{g,\Fp_r}^{\sigma}\simeq\rhobar_{g,\Fp_r}$ over~$\Fbar_r$.
Since $K/\Q$ is a cyclic extension, by~\cite[Chapter~III, Theorem~2.14]{Feit},
the representation $\rhobar_{g,\Fp_r}$ extends to
\[
\rhobar_r:G_\Q\longrightarrow\GL_2(\Fbar_r).
\]
The representation~$\rhobar_r$
is odd because $K$ is totally real and
$\det\rhobar_{g,\Fp_r}=\chi_r|_{G_K}$.

The extension $K/\Q$ is unramified away from~$r$, so inertia at any
rational prime different from~$r$ is contained in~$G_K$. Therefore
$\rhobar_r$ is unramified outside~$2r$, and
Corollary~\ref{cor:all-lattices} gives conductor exponent~$1$ at~$2$.
Thus its Serre level $N(\rhobar_r)=2$.

By Serre's conjecture (now a theorem
\cite{serreconj1,serreconj2}), together with~\cite[Theorem~3.4]{Edixhoven}, there is an integer~$t$ and a classical
newform~$f$ of weight~\(k(f)\), level~\(N(f)\) and a prime ideal~\(\mathfrak P_r\) above~\(r\) in its coefficient field satisfying
\begin{equation}\label{eq:classical-realization}
 \rhobar_{f,\mathfrak P_r}\simeq\rhobar_r\otimes\chi_r^t,
 \qquad N(f)=2,\qquad 2\leq k(f)\leq r+1.
\end{equation}
Moreover, there is no non trivial Dirichlet character of conductor dividing~$2$, so $f$ has trivial character and $k(f)$ is even. 

%%%%%%%%%%%
\subsection{The Legendre trace conditions}
%%%%%%%%%%%
Let $f$ be a classical newform of level $N$ and $q \nmid N$ a prime. For a prime $\fq \mid q$ in $K$, we define
\[
a_\fq(f) := \Tr \rho_{f, \lambda}|_{G_K}(\Frob_\fq)
\]
for any prime $\lambda \nmid q$ in $\Q_f$.
Recall that the residue degree of a prime~$q \neq r$ in~$K$ is  the minimum positive integer
 $f_q$ such that $q^{f_q}\equiv\pm1\pmod r$. Define the recurrence
\[
 B_0(X,D)=2,\qquad B_1(X,D)=X,
\]
and, for $j\geq2$,
\[
 B_j(X,D)=XB_{j-1}(X,D)-DB_{j-2}(X,D).
\]
\begin{proposition}\label{prop:base-change-formulas}
Let $f$ be a classical newform of weight $k\geq2$, trivial character
and level~$N$, and let $E/\Q$ be an elliptic curve. Let $q \neq r$ be a prime and $\fq \mid q$ be a prime
of~$K$. Suppose that $q\nmid N$ and that $E$ has good reduction at~$q$. Then
\[
 a_\fq(f)=B_{f_q}\bigl(a_q(f),q^{k-1}\bigr)
 \qquad\text{and}\qquad
 a_\fq(E)=B_{f_q}\bigl(a_q(E),q\bigr).
\]
\end{proposition}

\begin{proof}
Let $\alpha,\beta$ be the roots of the characteristic polynomial of Frobenius
$X^2-a_q(f)X+q^{k-1}$. Then
$a_q(f)=\alpha+\beta$, $\alpha\beta=q^{k-1}$, and
$a_\fq(f)=\alpha^{f_q}+\beta^{f_q}$. Since
\[
 \alpha^j+\beta^j
 =(\alpha+\beta)(\alpha^{j-1}+\beta^{j-1})
  -\alpha\beta(\alpha^{j-2}+\beta^{j-2}),
\]
the defining recurrence for~$B_j$ gives
\[
 a_\fq(f)=B_{f_q}\bigl(a_q(f),q^{k-1}\bigr).
\]
The proof for~$E$ is identical, with $k=2$.
\end{proof}

\begin{remark}\label{rem:multiplicative}
If $E/\Q$ has multiplicative reduction at~$q$, we still write
$a_q(E)$ and $a_\fq(E)$ for the traces of Frobenius. Then $a_q(E)=\pm(q+1)$ and
\[
 a_\fq(E)=B_{f_q}\bigl(\pm(q+1),q\bigr).
\]
\end{remark}

Now let $a,b$ be coprime integers and define
\[
L(t):y^2=x(x-1)(x-t), \qquad   t_0=\frac{a^r}{a^r+b^r}
\] 
and, 
for an odd prime $q\neq r$, define also the subset of~$\F_r$:
\begin{align}\label{eq:allowed-traces}
 C_{q,r}={}&\{\pm B_{f_q}(\pm(q+1),q) \pmod r\}\notag\\
 &{}\cup\left\{\pm B_{f_q}\left(a_q\left(L\left((1+u^r)^{-1}\right)\right),q\right) \pmod r:
 u\in\F_q^\times,\ 1+u^r\neq0\right\}.
\end{align}
Recall that the twist in the definition of $\widetilde{J_r}$ is quadratic hence, by
\cite[Theorem~4.1 and Remark~4.3]{xhyper_vol1_published}, we have
\begin{equation}
\label{eq:comparison}    
 \rhobar_{\widetilde{J}_r,\Fp_r}\simeq\rhobar_{L(t_0),r}|_{G_K}\otimes\eps,
 \qquad \eps^2=1.
\end{equation}
\begin{lemma}\label{lem:Legendre-condition}
Let $q$ be as above and suppose $p>C_1(q,r)$. Then, every newform~$f$ as in~\eqref{eq:classical-realization}
satisfies
$B_{f_q}(\bar a_q(f),q^{k-1})\in C_{q,r}$ where $\bar a_q(f) := a_q(f) \pmod{\mathfrak{P}_r}$.
\end{lemma}
\begin{proof}
Lemma~\ref{lem:largep1} gives $q\nmid c$ and exact equality of the
traces of~$g$ and $\widetilde{J_r}$ at every prime over~$q$.
Suppose first that $q\nmid ab$. Reducing $t_0$ modulo~$q$ gives
$t_0=(1+u^r)^{-1}$ with $u=b/a\in\F_q^\times$ and $1+u^r\neq0$.
The curve $L(t_0)$ has good reduction and~\eqref{eq:comparison} together with 
Proposition~\ref{prop:base-change-formulas}
gives 
the corresponding term in the second set of~\eqref{eq:allowed-traces}.
If $q\mid ab$, the Legendre curve has multiplicative reduction, giving
a term in the first set.  
Finally, the twist $\chi_r^t$ multiplies the trace at a prime over~$q$
by $q^{tf_q}\in\{1,-1\}$ in~$\F_r$. This sign is already included in
$C_{q,r}$. 
\end{proof}

%%%%%%%%%%%
\subsection{A computational criterion}
%%%%%%%%%%%
For an even weight~$k$, let
$S_k(\Gamma_0(2),\Z)$ denote the space of cusp forms
with integral Fourier coefficients, and put
\[
S_k^{\mathrm{new}}(\Gamma_0(2),\Z)
=
S_k^{\mathrm{new}}(\Gamma_0(2),\complex)
\cap S_k(\Gamma_0(2),\Z).
\]
Both are free $\Z$-modules whose complex spans are the corresponding spaces of cusp forms. For the full space this follows from Proposition~\ref{prop:appendix-integral-basis} below. For the newspace, let $f$ be a normalized newform of level~$2$ and coefficient field~$E$. For $\alpha\in\calO_E$ the form
\[
 \sum_{\sigma:E\hookrightarrow\complex}\sigma(\alpha)\,{}^\sigma f
\]
has integral Fourier coefficients and belongs to the newspace, since the conjugates of~$f$ are newforms of the same weight, level and trivial character. Taking a $\Z$-basis $\alpha_1,\ldots,\alpha_d$ of~$\calO_E$, the nondegeneracy of the trace pairing implies that the corresponding forms span the same complex vector space as the Galois conjugates of~$f$.
We now define
\[
 S_{\Z_r}=S_k(\Gamma_0(2),\Z)\otimes_\Z\Z_r,
 \qquad
 L_{r,k}=S_k^{\mathrm{new}}(\Gamma_0(2),\Z)
          \otimes_\Z\Z_r,
 \qquad
 \overline L_{r,k}=L_{r,k}\otimes_{\Z_r}\F_r.
\]

The integral newspace is saturated in the full
integral cusp space, since it is the intersection
of the latter with a complex vector subspace.
The quotient is therefore free over~$\Z$, and
extension of scalars to~$\Z_r$ shows that
$L_{r,k}$ is saturated in~$S_{\Z_r}$.
Consequently, $\overline L_{r,k}$ embeds into the
reduced full cusp space. Let $f$ be a normalized newform of weight~$k$ and level~$2$, and let $\mathfrak P_r$ be a prime of its coefficient field~$E$ above~$r$. By Proposition~\ref{prop:appendix-integral-basis}, the integral coefficients of~$f$ imply that its coordinates in the basis of the full cusp space belong to~$\calO_{E_{\mathfrak P_r}}$. Since the integral newspace is a direct summand of the integral cusp space, this gives $f\in L_{r,k}\otimes_{\Z_r}\calO_{E_{\mathfrak P_r}}$. Reducing modulo~$\mathfrak P_r$ gives a nonzero eigenvector in $\overline L_{r,k}\otimes_{\F_r}\Fbar_r$, since the first Fourier coefficient of~$f$ is~$1$.

From dimension formulas we have
$S_k^{\mathrm{new}}(\Gamma_0(2))=0$ for $k=2,4,6,12$. We define
\begin{equation}\label{eq:weight-set}
 \calW_r=\{k:8\leq k\leq r+1,\ k\text{ even},\ k\neq12\}
\end{equation}
and, for $q \neq r$ and odd prime, define also  
\begin{equation}\label{eq:Hecke-test-polynomial}
 P_{q,r,k}(X)=\prod_{c\in C_{q,r}}
       \bigl(B_{f_q}(X,q^{k-1})-c\bigr)\in\F_r[X].
\end{equation}
Noting that the Hecke operators $T_\ell$ for $\ell\nmid2$ preserve $\overline L_{r,k}\otimes\Fbar_r$, we obtain a computationally testable criterion.

\begin{proposition}\label{prop:finite-criterion}
Fix $r\geq5$ a prime. Suppose that, for every $k\in\calW_r$, there is a finite
set~$\calP_{r,k}$ of odd primes different from~$r$ such that
\begin{equation}\label{eq:zero-kernel0}
 \bigcap_{q\in\calP_{r,k}}
       \ker P_{q,r,k}(T_q\mid\overline L_{r,k})=0.
\end{equation}
%There is a constant~\(B_4(r) > B_3(r)\) depending only on~\(r\) such that if~\(p > B_4(r)\), 
Then the obstructing form~$g$ has reducible~$\rhobar_{g,\Fp_r}$, for all sufficiently large primes~$p$, with a bound depending only on~$r$.
\end{proposition}
\begin{proof} Suppose $\rhobar_{g,\Fp_r}$ is irreducible. There is a newform~$f$ of weight~$k = k(f) \in\calW_r$ and a prime ideal~\(\mathfrak{P}_r\) above~\(r\) in its coefficient field as in
\eqref{eq:classical-realization}. The reduction $\bar{f}$ of its 
Fourier expansion modulo~$\mathfrak{P}_r$ gives a non-zero vector in
$\overline L_{r,k}\otimes\Fbar_r$.
Note that the condition in  Lemma~\ref{lem:Legendre-condition} is equivalently $P_{q,r,k}(\bar a_q(f))=0$.
Therefore, for $p>\max_{q\in\calP_{r,k}}C_1(q,r)$, the nonzero vector $\bar f$ belongs to the intersection of the kernels in~\eqref{eq:zero-kernel0} after extending scalars to~$\Fbar_r$. Since extension of scalars preserves the vanishing in~\eqref{eq:zero-kernel0}, this is a contradiction.
There are finitely many weights and auxiliary primes, so all bounds
can be absorbed into one constant depending only on~$r$.
\end{proof}

%%%%%%%%%%%
\section{First case solutions}
%%%%%%%%%%%

We keep the previous notation and assumptions.

From now on, we further assume that~$r\mid a+b$. We first exclude the
possibility that $\rhobar_{g,\Fp_r}$ is irreducible using the Legendre descent of the previous section. We then rule out the reducible case by a Kummer norm argument.

%%%%%%%%%%%
\subsection{Applying Legendre descent}
%%%%%%%%%%%

In Proposition~\ref{prop:refined-reducibility} we have showed that $\rhobar_{g,\Fp_r}^{ss} \simeq 1 \oplus \chi_r$ under the assumption that $\rhobar_{g,\Fp_r}$ is reducible. In Theorem~\ref{thm:main-Legendre} below we establish that this is always the case for $r\in\calL$. 
\begin{proposition}\label{prop:computed-range}
For every $r\in\calL$ and $k\in\calW_r$, condition~\eqref{eq:zero-kernel0}
holds for a suitable finite set of auxiliary primes.
\end{proposition}

\begin{proof}
Using {\tt Magma}~\cite{code}, we carry out the calculation described in
Appendix~\ref{app:finite-computation}. In fact, the computation proves the
stronger vanishing
\[
 W_{r,k}\cap
 \bigcap_{q\in\calP_{r,k}}
 \ker P_{q,r,k}(T_q\mid\overline S_{r,k})=0.
\]
By Proposition~\ref{prop:appendix-general-superspace}, this implies condition~\eqref{eq:zero-kernel0}. The largest auxiliary prime used is $q=67$.

We also provide an independent implementation using the {\tt Magma} routines {\tt NewSubspace} and {\tt HeckeOperator}, which is much slower but provides an independent check for $r<100$.
\end{proof}

The following result uses the Legendre descent.

\begin{theorem}\label{thm:main-Legendre}
Let $r\in\calL$. There is a constant $B_4(r) > B_3(r)$ such that the following holds. 
If $(a,b,c)$ is a primitive non-trivial solution to~\eqref{main-equ:other} for exponent
$p>B_4(r)$ and such that $r \mid a+b$ and $2 \nmid c$, then $\rhobar_{g,\Fp_r}$ is reducible.
\end{theorem}
 \begin{proof}
For each $r\in\calL$, combine Propositions~\ref{prop:finite-criterion} and~\ref{prop:computed-range}, enlarging the resulting bound on~$p$ to
absorb the constants already imposed in the previous sections.
\end{proof}

\begin{remark}\label{rem:inertness-irreducible}
For $r \in \calL$ the prime $2$ is inert in $K$, but this has not been used in the argument so far, except in the computation of Proposition~\ref{prop:computed-range}. This can also be avoided. Indeed, computing with all primes $r < 150$, when $2$ is not inert in $K$, the intersection in Proposition~\ref{prop:computed-range} can leave reducible residual eigensystems 
(their reducibility can be certified by
the Sturm bound), for example 
for $(r,k)=
(17,8),(31,10),(41,20)$.
These cannot give rise to the irreducible $\rhobar_{f,\mathfrak{P}_r}$.
\end{remark}

%%%%%%%%%%%
\subsection{Non-existence of certain Kummer extensions}%\label{ss:Kummer}
%%%%%%%%%%%

To obtain the final contradiction, we  generalize the reasoning in \cite[Proposition 3.20 and Lemma 3.21]{DarmonDuke} in a way that it does not require regularity assumptions or class group computations. 

Assume that~$\rhobar_{g,\Fp_r}$ is reducible. 
By Proposition~\ref{prop:refined-reducibility} and
Lemma~\ref{lem:two-lattices}, we may choose a $G_K$-stable lattice
$\Lambda$ for $\rho_{g,\Fp_r}$ whose reduction has the form
\begin{equation}\label{eq:reverse-extension}
 \rhobar_\Lambda\simeq
\left(\begin{array}{cc}
1&\Psi\\
0&\chi_r
\end{array}\right)\end{equation}
and is nonsplit.

\begin{lemma}\label{lem:split-at-r}
The restriction of~$\rhobar_\Lambda$ to~$G_{K_{\Fq_r}}$ is isomorphic
to $1\oplus\chi_r|_{G_{K_{\Fq_r}}}$.
\end{lemma}

\begin{proof}
Compare~\eqref{eq:steinberModr} with the  semisimplifications in
Proposition~\ref{prop:refined-reducibility} locally at $G_{K_{\fq_r}}$.
In each direct sum there is a unique character unramified on~$I_{\Fq_r}$,
namely $1$ and $\bar\delta$, respectively. Hence $\bar\delta=1$.
Since $\delta$ is quadratic and $r$ is odd, it follows that $\delta=1$.
Therefore, the representation in \eqref{eq:Steinberg-r}
has a
cyclotomic invariant line, giving a $\chi_r$-line in~$\rhobar_\Lambda$. The
representation~\eqref{eq:reverse-extension} also has an invariant line, and
the two lines are distinct because $\chi_r|_{I_{\Fq_r}}$ is non-trivial.
Thus $\rhobar_\Lambda$ restricted to $G_{K_{\fq_r}}$  splits.
\end{proof}

\begin{lemma}\label{lem:Kummer-norm}
Suppose that $2$ is inert in~$K$ and
$2^{r-1}\not\equiv1\pmod{r^2}$.
Let $\xi\in H^1(G_K,\mu_r)$ be unramified outside the primes above
$2r$ and trivial on $G_{K_{\Fq_r}}$. Then $\xi$ is unramified at~$2$.
\end{lemma}

\begin{proof}
Consider the Kummer exact sequence of $G_K$-modules
\[
 1\longrightarrow \mu_r
 \longrightarrow \overline K^{\,\times}
 \xrightarrow{\,(\cdot)^r\,}
 \overline K^{\,\times}
 \longrightarrow 1.
\]
Taking $G_K$-cohomology gives the exact sequence
\[
 K^\times
 \xrightarrow{\,(\cdot)^r\,}
 K^\times
 \xrightarrow{\delta}
 H^1(G_K,\mu_r)
 \longrightarrow
 H^1(G_K,\overline K^{\,\times}),
\]
and since $H^1(G_K,\overline K^{\,\times})=0$ by Hilbert~90,
the homomorphism~$\delta$ induces an isomorphism
\[
 K^\times/K^{\times r}
 \xrightarrow{\;\sim\;}
 H^1(G_K,\mu_r).
\]
Notice that this does not require $\mu_r\subset K$, since $\mu_r$
is endowed with its natural $G_K$-action. Explicitly, if
$\alpha\in K^\times$ and $\beta\in\overline K^\times$ satisfies
$\beta^r=\alpha$, then $\delta(\alpha)$ is represented by the cocycle
\[
 \sigma\longmapsto\frac{\sigma(\beta)}{\beta}\in\mu_r.
\]

Represent $\xi$ by $\alpha\in K^\times$ under this Kummer
isomorphism. Let $\ell\neq r$ be a prime and $\fq\mid\ell$ a prime
of~$K$. Under the local Kummer isomorphism
\[
 H^1(G_{K_\fq},\mu_r)\simeq
 K_\fq^\times/K_\fq^{\times r},
\]
the restriction of~$\xi$ to $G_{K_\fq}$ is also represented
by~$\alpha$. This class is unramified if and only if its restriction
to inertia is trivial, equivalently if
$\alpha\in(K_\fq^{\mathrm{un},\times})^r$.
Write $\alpha=\pi^m u$, with $m=v_\fq(\alpha)$ and
$u\in\calO_{K_\fq}^\times$, where $\pi$ is a uniformizer
of~$K_\fq$. Since $K_\fq^{\mathrm{un}}/K_\fq$ is unramified, the element $\pi^m$ can be an $r$-th power in $K_\fq^{\mathrm{un}}$ only
if $r\mid m$; since $\ell\neq r$, every unit of
$K_\fq$ is an $r$-th power 
in~$K_\fq^{\mathrm{un}}$. Thus, at all primes $\fq\nmid r$,
the class~$\xi$ is unramified at~$\fq$ if and only if
\[
 v_\fq(\alpha)\equiv0\pmod r.
\]
Recall that $n=[K:\Q]=(r-1)/2$, and set
$t=v_{\Fq_2}(\alpha)$. Since $\xi$ is unramified outside $2$ by assumption, we have
$v_\fq(\alpha)\equiv0\pmod r$ for every $\fq\neq\fq_2$. Hence
\begin{equation}\label{eq:global-norm}
 N_{K/\Q}(\alpha)=\pm2^{nt}b^r
 \qquad\text{for some }b\in\Q^\times.
\end{equation}
Since $\fq_r$ is the unique prime of $K$ above~$r$, the image of
$N_{K/\Q}(\alpha)$ in $\Q_r^\times$ is
$N_{K_{\fq_r}/\Q_r}(\alpha)$. Moreover, the class~$\xi$ is
trivial at~$\fq_r$ by assumption, so $\alpha=\beta^r$ for some
$\beta\in K_{\fq_r}^\times$. Hence
\[
 N_{K_{\fq_r}/\Q_r}(\alpha)
 =N_{K_{\fq_r}/\Q_r}(\beta)^r
 \in\Q_r^{\times r}.
\]
Since $r$ is odd, $-1$ is an $r$-th power, and so
$2^{nt}\in\Q_r^{\times r}$. If $r\nmid t$, then $r$ is coprime to~$nt$ and it follows that
$2$ itself is an $r$-th power in~$\Q_r$. Writing $2=x^r$ with
$x\in\Z_r^\times$, Fermat's theorem gives $x^{r-1}\equiv1\pmod r$,
and hence
$2^{r-1}=(x^{r-1})^r\equiv1\pmod{r^2}$, a contradiction with our
assumption. Thus $r\mid t$ and~$\xi$ is unramified at~$\Fq_2$.
\end{proof}

We are now ready to prove the following statement.
\begin{theorem}\label{thm:no-reducible-obstruction}
Suppose that $2$ is inert in~$K$ and $2^{r-1} \not\equiv 1 \pmod{r^2}$. For $p$ sufficiently large in terms of~$r$, a non-trivial primitive solution to~\eqref{main-equ:other} satisfying $r\mid a+b$ and $2 \nmid c$ gives rise to obstructing forms~$g$ with $\rhobar_{g,\Fp_r}$ irreducible.
\end{theorem}

\begin{proof}
Suppose that~\(p > B_3(r)\) and~$\rhobar_{g,\Fp_r}$ is reducible. Choose a $G_K$-stable lattice $\Lambda$ for $\rho_{g,\Fp_r}$ so that $\rhobar_{\Lambda}$ is as in
\eqref{eq:reverse-extension}. The cocycle
$h\mapsto\Psi(h)/\chi_r(h)$ defines a class
\[
 \xi\in H^1(G_K,\F_r(\chi_r^{-1}))
       =H^1(G_K,\F_r(\chi_r))\simeq H^1(G_K,\mu_r),
\]
where $\chi_r$ is restricted to~$G_K$. The class is unramified
outside~$2r$ because $\rho_{g,\Fp_r}$ is, and it is locally trivial at
$r$ by Lemma~\ref{lem:split-at-r}. By Lemma~\ref{lem:Kummer-norm} it
is unramified at~$2$.
Since $\chi_r|_{G_K}$ is also unramified at~$2$, the reduction
$\rhobar_\Lambda$ is unramified at 2, contradicting
Lemma~\ref{lem:two-lattices}.
\end{proof}

\begin{proof}[Proof of Theorem~\ref{main-asymptotic-complete}]
For $r\in\calL$, take $B(r)$ large enough for
Theorem~\ref{thm:main-Legendre} and Theorem~\ref{thm:no-reducible-obstruction}.
Note that all primes $r \in \calL$ satisfy $2^{r-1} \not\equiv 1 \pmod{r^2}$. Indeed, the only prime $5\leq r<3000$ satisfying the Wieferich congruence is $1093$, and the order of~$2$ modulo~$1093$ is~$364$, so $2$ is not inert in~$\Q(\zeta_{1093})^+$.

A putative solution with $p>B(r)$ gives an obstructing form~$g$ whose
residual representation is reducible by Theorem~\ref{thm:main-Legendre}
and irreducible by 
Theorem~\ref{thm:no-reducible-obstruction}, a contradiction.
\end{proof}

\begin{remark}
The norm argument in Lemma~\ref{lem:Kummer-norm} does not show that~$\xi$ vanishes globally; it only
excludes the ramification at~$2$ forced by the chosen stable lattice.
Thus no regularity or class number hypothesis is needed, contrasting with Darmon's~\cite[Proposition 3.20]{DarmonDuke}.

The appearance of the congruence $2^{r-1}\equiv1\pmod{r^2}$ is reminiscent of Wieferich's criterion for the first case of Fermat's Last Theorem (see~\cite[Theorem~1.1]{KatzWieferich}). In our setting the congruence is equivalent to $2\in\Q_r^{\times r}$: indeed, $\Z_r^\times=\mu_{r-1}\times(1+r\Z_r)$ and $(1+r\Z_r)^r=1+r^2\Z_r$. If the congruence holds, the Kummer class of~$2$ over~$K$ is trivial at~$\fq_r$ and unramified away from~$2$, but ramified at~$2$. Thus the hypothesis on the Wieferich congruence cannot simply be omitted from the argument in Lemma~\ref{lem:Kummer-norm}.

If~$2$ has
more than one prime in~$K$, the norm controls only the sum of the
corresponding valuations modulo~$r$, rather than each valuation
separately. This is the only place where inertness is used in the theoretical argument for the first case.
\end{remark}

\appendix

%%%%%%%%%%%
\section{Computational aspects}
\label{app:finite-computation}
%%%%%%%%%%%

The computational component of the arguments in this paper are in Proposition~\ref{prop:computed-range}. % and~\ref{prop:quartic-computation}. 
Here we describe the calculations in their proofs that work directly over~$\F_r$ instead of computing with spaces of newforms in characteristic 0. For primes $r<1000$ in $\calL$, this requires about 30 minutes of computations, compared to a few hours to reach primes up to 150 using the standard characteristic 0 approach.

%%%%%%%%%%%
%\subsection{An integral $q$-expansion model for level $2$}
%%%%%%%%%%%

Let $Q=e^{2\pi i z}$ and let
\[
 E_2(z)=1-24\sum_{n\geq1}\sigma_1(n)Q^n,
 \qquad \sigma_1(n)=\sum_{d\mid n}d.
\]
Although $E_2$ is not modular, the combination
\[
 A_2=2E_2(2z)-E_2(z)
\]
is a modular form of weight~$2$ on~$\Gamma_0(2)$. We also put
\[
 D_4=\frac{\eta(2z)^{16}}{\eta(z)^8},
 \qquad F_8=\eta(z)^8\eta(2z)^8,
\]
where $\eta(z)=Q^{1/24}\prod_{n\geq1}(1-Q^n)$ is the Dedekind eta function. By the criterion for eta quotients in~\cite[Theorems~1.64 and~1.65]{Ono}, $D_4$ and~$F_8$ are modular forms on~$\Gamma_0(2)$ of weights~$4$ and~$8$ with trivial character. Their orders at the cusps $\infty$ and~$0$ are $(1,0)$ and $(1,1)$, respectively, so $F_8$ is a cusp form. All three forms have integral Fourier coefficients and their leading terms are $1,Q,Q$, respectively.

For even $k\geq0$, let $M_k(\Gamma_0(2),\Z)$ denote the space of modular forms with integral Fourier coefficients. The monomials $A_2^{k/2-2j}D_4^j$, for $0\leq j\leq\lfloor k/4\rfloor$, have distinct leading terms $Q^j$. Since $[\SL_2(\Z):\Gamma_0(2)]=3$, the valence formula (see~\cite[Section~1.3]{Zagier}) bounds the order at infinity of a nonzero modular form of weight~$k$ by~$k/4$. Successively subtracting integer multiples of the monomials shows that they form an integral basis. In particular, the ring of modular forms
\[
 M_*(\Gamma_0(2),\Z)=\Z[A_2,D_4].
\]
We obtain similarly an integral basis of the cusp space, which we give explicitly in the next proposition.

\begin{proposition}\label{prop:appendix-integral-basis}
Let $k\geq8$ be even, and set
\[
 s=\frac{k-8}{2},
 \qquad
 d=\left\lfloor\frac{k}{4}\right\rfloor-1.
\]
Then
\[
 b_j=F_8A_2^{\,s-2j}D_4^j,
 \qquad
 0\leq j\leq\left\lfloor\frac{s}{2}\right\rfloor,
\]
is a $\Z$-basis of $S_k(\Gamma_0(2),\Z)$. Its elements have respective
leading terms $Q,Q^2,\ldots,Q^d$
with leading coefficient one. Consequently, for every prime~$r$, the same
forms give a $\Z_r$-basis of
\[
 S_k(\Gamma_0(2),\Z_r)
 =S_k(\Gamma_0(2),\Z)\otimes\Z_r.
\]
\end{proposition}

\begin{proof}
Since every cusp form vanishes at both cusps,
the valence formula for $\Gamma_0(2)$ gives
\[
\ord_\infty(h)\le \frac{k}{4}-1
\]
for every nonzero $h\in S_k(\Gamma_0(2))$.
The forms $b_j$ have integral Fourier coefficients
and satisfy
\[
b_j=Q^{j+1}+O(Q^{j+2}).
\]
Given $h\in S_k(\Gamma_0(2),\Z)$, successively
subtracting integer multiples of the $b_j$
produces a cusp form whose order at infinity is
at least $d+1=\lfloor k/4\rfloor$.
The valence bound forces this form to vanish.
Since the $b_j$ have distinct leading terms,
they are also linearly independent.
Thus they form a $\Z$-basis, and tensoring
with $\Z_r$ gives the last statement.
\end{proof}
In particular, the subring of cusp forms $S_*(\Gamma_0(2),\Z)=F_8\Z[A_2,D_4]$.

We denote by $U_2$ the standard Hecke operator at the prime dividing the
level. For a prime $\ell\neq2$, we denote by $T_\ell$ the usual Hecke
operator. On Fourier expansions,
\begin{align}
 U_2\left(\sum_{n\geq1}a_nQ^n\right)
   &=\sum_{n\geq1}a_{2n}Q^n,
   \label{eq:appendix-U2}\\
 T_\ell\left(\sum_{n\geq1}a_nQ^n\right)
   &=\sum_{n\geq1}
   \left(a_{\ell n}+\ell^{k-1}a_{n/\ell}\right)Q^n,
   \qquad \ell\neq2,
   \label{eq:appendix-Tell}
\end{align}
where $a_{n/\ell}=0$ when $\ell\nmid n$.

\begin{lemma}\label{lem:appendix-hecke-precision}
Let $d=\dim S_k(\Gamma_0(2))$. The matrix of $T_\ell$ in the basis of
Proposition~\ref{prop:appendix-integral-basis} is determined by the Fourier
coefficients of the basis elements through $Q^{\ell d}$. For $U_2$,
coefficients through $Q^{2d}$ suffice.
\end{lemma}

\begin{proof}
The first $d$ coefficients determine the coordinates of every cusp
form in the basis of Proposition~\ref{prop:appendix-integral-basis}. For
$1\leq n\leq d$, the coefficient of $Q^n$ in $T_\ell b_j$ depends only on
the coefficients of $b_j$ at the indices $\ell n$ and $n/\ell$. Hence
coefficients through $Q^{\ell d}$ determine the first $d$ coefficients of
$T_\ell b_j$, and therefore its coordinates. The argument for $U_2$ is the
same.
\end{proof}

From this lemma, a finite truncation of the $b_j$ give the exact matrices of the Hecke
operators, and reducing these matrices modulo~$r$ gives the corresponding
operators on the space
\[
 \overline S_{r,k}=S_k(\Gamma_0(2),\Z)\otimes\F_r
\]
in the basis obtained by reduction modulo~$r$ of the $b_j$.

The next result describes the calculation underlying
Proposition~\ref{prop:finite-criterion}. 
The only part of the characteristic zero newspace required for the 
calculation is its local constraint at~$2$. Define
\begin{equation}\label{eq:appendix-W}
 W_{r,k}
 =\ker(U_2^2-2^{k-2}I\mid\overline S_{r,k}).
\end{equation}
Recall the polynomials~$P_{q,r,k}(X)$ from~\eqref{eq:Hecke-test-polynomial}.

\begin{proposition}\label{prop:appendix-general-superspace}
Let $r\geq5$ be prime and let $k\in\calW_r$. Then
\[
 \overline L_{r,k}\subset W_{r,k}.
\]
Consequently, if a finite set $\calP_{r,k}$ of odd primes different
from~$r$ satisfies
\begin{equation}\label{eq:appendix-general-zero}
 W_{r,k}\cap
 \bigcap_{q\in\calP_{r,k}}
 \ker P_{q,r,k}(T_q\mid\overline S_{r,k})=0,
\end{equation}
then
\[
 \bigcap_{q\in\calP_{r,k}}
 \ker P_{q,r,k}(T_q\mid\overline L_{r,k})=0.
\]
The same statements hold after extension of scalars from $\F_r$ to
$\Fbar_r$.
\end{proposition}

\begin{proof}
By the saturation argument in 
Section~\ref{s:Legendre}, the reduction
$\overline L_{r,k}$ injects into $\overline S_{r,k}$. 

By~\cite[Theorem~4.6.17(2)]{Miyake}, every newform of level 2 and trivial character satisfies
\[
 U_2f=a_2(f)f,
 \qquad
 a_2(f)^2=2^{k-2},
\]
hence $U_2^2=2^{k-2}I$ in the characteristic zero newspace. Therefore, it also
holds on $L_{r,k}$ and reduction modulo~$r$ gives 
$\overline L_{r,k}\subset W_{r,k}$.

The operators $T_q$, for $q\neq2$, preserve $\overline L_{r,k}$. Hence the
intersection occurring on $\overline L_{r,k}$ is contained in the left hand
side of~\eqref{eq:appendix-general-zero}, and is therefore zero. Finally,
extension of scalars is exact, so the same vanishing holds over~$\Fbar_r$.
\end{proof}

\end{document}